\documentclass[11pt,a4paper]{amsart}
\usepackage[T1]{fontenc}
\usepackage{lmodern}
\usepackage[margin=30mm]{geometry}
\usepackage{amsmath,amssymb,mathtools}
\usepackage{xcolor}
\newcommand{\uli}[1]{{\color{black}#1}}
\usepackage{tikz-cd}
\usepackage[hidelinks]{hyperref}
\hypersetup{pdftitle={Motivic Dirac and dual Dirac maps for groups acting on trees}}

\DeclareMathOperator{\Sp}{Sp}
\DeclareMathOperator{\Sh}{Sh}
\DeclareMathOperator{\Fun}{Fun}
\DeclareMathOperator{\Mot}{Mot}
\DeclareMathOperator{\Map}{Map}
\newcommand{\Prd}{\mathrm{Pr}^{\mathrm L}_{\mathrm{dual}}}
\newcommand{\SI}{\mathrm{SI}^{\mathrm{str}}}
\newcommand{\hB}{\hfill\ensuremath{\square}}
\newcommand{\one}{\mathbf 1}
\newcommand{\U}{U_{\mathrm{loc}}}
\newcommand{\cF}{\mathcal F}
\newcommand{\cG}{\mathcal G}
\newtheorem{theorem}{Theorem}
\newtheorem{lemma}{Lemma}[section]
\newtheorem{proposition}[lemma]{Proposition}
\newtheorem{corollary}[theorem]{Corollary}
\theoremstyle{definition}
\newtheorem{example}{Example}[section]

\title{Motivic Dirac and dual Dirac maps for groups acting on trees}
\author{Ulrich Bunke}
\address{Fakult\"at f\"ur Mathematik, Universit\"at Regensburg, 93040 Regensburg, Germany}
\email{ulrich.bunke@mathematik.uni-regensburg.de}
\author{Benjamin D\"unzinger}
\address{Fakult\"at f\"ur Mathematik, Universit\"at Regensburg, 93040 Regensburg, Germany}
\email{benjamin.duenzinger@gmail.com}
\date{}

\begin{document}

\begin{abstract}
We prove that categorical assembly for the family of finite subgroups is strongly split injective for the fundamental group of a connected graph of groups if and only if it is strongly split injective for every vertex group. To this end, for a discrete group acting without inversions on a tree, we construct Dirac and dual Dirac maps in equivariant localizing motives for the family of subgroups fixing a vertex. 
\end{abstract}

\maketitle

\tableofcontents

\section{Introduction and statement of the results}\label{sec:introduction}

For an anima $A$, write $\Mot(A)$ for the target of the universal finitary localizing invariant of $\Fun(A,\Prd)$, where $\Prd$ is the category of dualizable presentable stable categories and strongly continuous functors. We use the extension of $\Mot$ to light global anima recalled in Section~\ref{subsec:motivic-background}. D\"unzinger introduced categorical assembly in this setting \cite[Definition~4.1 and Proposition~2.42]{Duenzinger}. For a discrete group $G$ and a family $\cF$ of subgroups, the canonical map $\mu_{\cF}\colon E_{\cF}G\to BG$ induces the categorical assembly functor
\begin{equation}\label{eq:categorical-assembly}
 (\mu_{\cF})_!\colon\Mot(E_{\cF}G)\longrightarrow\Mot(BG)
\end{equation}
as the left adjoint to restriction $\mu_{\cF}^*$. The assembly map is the counit of this adjunction, a natural transformation of endofunctors of $\Mot(BG)$.
\[
 \epsilon_{\cF}\colon (\mu_{\cF})_!\mu_{\cF}^*\longrightarrow\mathrm{id}_{\Mot(BG)}.
\]

Following D\"unzinger \cite[Definition~4.23 and Proposition~4.25]{Duenzinger}, we call \eqref{eq:categorical-assembly} \emph{strongly split injective} if it exhibits its source as a direct summand in the category of stable presentable categories and colimit-preserving functors. Split injectivity of the motivic assembly map implies split injectivity of assembly for any finitary localizing invariant, such as algebraic $K$-theory, naturally in the coefficients in $\Mot(BG)$.


Write $\SI$ for the class of discrete groups for which categorical assembly for the family of finite subgroups is strongly split injective. 
Graphs of groups are recalled in Section \ref{subsec:bass-serre-background}.
\begin{theorem}\label{thm:graphs}
The fundamental group of a connected graph of groups belongs to $\SI$ if and only if every vertex group belongs to $\SI$.
\end{theorem}

For a discrete group $G$ acting without inversions on a nonempty tree $T$, write $\cF_T$ for the family of subgroups fixing a vertex and $\one_G$ for the tensor unit of $\Mot(BG)$. We call the component at $\one_G$ of the assembly counit for $\cF_T$ the \emph{Dirac map for the family $\cF_T$}. We call a left inverse of this map a \emph{dual Dirac map for the family $\cF_T$}.

\begin{theorem}\label{thm:tree}
For a discrete group $G$ acting without inversions on a nonempty tree $T$, a dual Dirac map for the family $\cF_T$ exists.
\end{theorem}

It has counterparts in equivariant $KK$-theory and equivariant algebraic $kk$-theory. Our construction is motivated by Pimsner's tree triangle in equivariant Kasparov theory \cite[\S 4]{Pimsner} and Nico's algebraic analogue \cite[Theorem~4.59]{Nico}. The analytic approach builds on the work of Julg and Valette on Fredholm modules associated to tree actions \cite{JulgValette}. On the algebraic side, $kk$-theory was introduced by Corti\~nas and Thom \cite{CortinasThom} and extended to the equivariant setting by Ellis \cite{Ellis}. In the present paper, we use   spectral sheaves on an ample  groupoid associated to the tree.

The composition of the Dirac map with the dual Dirac map is an idempotent endomorphism of $\one_G$ and is called the motivic $\gamma$-element for the family $\cF_T$, as in \eqref{eq:gamma-family}. The proof of Theorem~\ref{thm:tree} is completed at the end of Section~\ref{sec:fixed-vertex}, where this composition is displayed in \eqref{eq:tree-gamma}.
This is a motivic analogue of the $\gamma$-element introduced by Kasparov in equivariant $KK$-theory through the Dirac--dual Dirac construction \cite{Kasparov}. Thus Theorem \ref{thm:tree} asserts the existence of a motivic $\gamma$-element.

D\"unzinger proved that $\SI$ is closed under subgroups, finite-index overgroups, extensions, arbitrary free products, and filtered colimits with injective transition maps \cite[Theorem~9.6(1)--(3), (6), and~(7)]{Duenzinger}.
The following corollary adds an inheritance property for groups acting on trees to this list.

\begin{corollary}\label{cor:closure}
A discrete group acting on a nonempty tree belongs to $\SI$ if and only if every vertex stabilizer belongs to $\SI$.
\end{corollary}
\begin{proof}
Write $G$ for the group and $T$ for the tree. 
Recall that categorical assembly \eqref{eq:categorical-assembly} for a family $\cF$ is strongly split injective if and only if the counit $\epsilon_{\cF}(\one_G):(\mu_{\cF})_{!} \mu_{\cF}^{*}\one_G\to \one_G$  admits a left inverse \cite[Proposition~4.25(8)]{Duenzinger}. The transitivity theorem states that if $\cF$ contains every finite subgroup of $G$ and categorical assembly for $\cF$ is strongly split injective, then $G\in\SI$ if and only if $H\in\SI$ for every $H\in\cF$ \cite[Theorem~9.6(4)]{Duenzinger}.

First assume that the action is without inversions. A finite subgroup preserves the finite subtree spanned by any one of its vertex orbits. The centre of that subtree is a vertex or an edge. In the edge case the absence of inversions gives a fixed endpoint. Thus $\cF_T$ contains every finite subgroup of $G$. Theorem~\ref{thm:tree} gives a left inverse to $\epsilon_{\cF_T}(\one_G)$, so the criterion above gives strong split injectivity for $\cF_T$. Transitivity now gives $G\in\SI$ if and only if every member of $\cF_T$ belongs to $\SI$. Every member of $\cF_T$ is a subgroup of a vertex stabilizer, and every vertex stabilizer belongs to $\cF_T$. Closure under subgroups gives the claim.

For a general action, let $T'$ be the barycentric subdivision of $T$. The action on $T'$ is without inversions. Its vertex stabilizers are the vertex stabilizers of $T$ and the setwise stabilizers of edges of $T$. The pointwise stabilizer of an edge lies in its endpoint stabilizers and has index at most two in its setwise stabilizer. Hence, if every vertex stabilizer of $T$ lies in $\SI$, then every vertex stabilizer of $T'$ lies in $\SI$ by closure under subgroups and finite-index overgroups. The case without inversions applied to $T'$ gives $G\in\SI$. Conversely, if $G\in\SI$, then its vertex stabilizers lie in $\SI$ by closure under subgroups.
\end{proof}

\begin{proof}[Proof of Theorem~\ref{thm:graphs} assuming Theorem~\ref{thm:tree}]
The fundamental group of a connected graph of groups acts without inversions on the Bass--Serre tree recalled in Section~\ref{subsec:bass-serre-background}. Its vertex stabilizers are the images of the vertex-group embeddings \eqref{eq:vertex-stabilizer}. The claim follows from Corollary~\ref{cor:closure}.
\end{proof}

\begin{corollary}\label{cor:amalgam-hnn}
For injections $A\hookrightarrow G_1$ and $A\hookrightarrow G_2$, and for injections $i_0,i_1\colon A\hookrightarrow H$, we have
\begin{equation}\label{eq:amalgam-hnn}
\begin{aligned}
 G_1 *_A G_2\in\SI
 &\quad\Longleftrightarrow\quad G_1\in\SI \text{ and } G_2\in\SI,\\
 \operatorname{HNN}(H;i_0,i_1)\in\SI
 &\quad\Longleftrightarrow\quad H\in\SI.
\end{aligned}
\end{equation}
\end{corollary}
\begin{proof}
Apply Theorem~\ref{thm:graphs} to the graph of groups with one edge joining two vertices and to the graph of groups with one vertex and one loop, respectively.
\end{proof}

Section~\ref{sec:background} recalls Bass--Serre theory and the motivic assembly formalism. Section~\ref{sec:dirac} identifies the component of the assembly counit at the tensor unit with the Dirac map, and Sections~\ref{sec:endpoint-functors}--\ref{sec:fixed-vertex} construct the dual Dirac map and compute its restriction. Section~\ref{sec:consequences} applies the results to groups acting on trees.

\section{Background}\label{sec:background}

\subsection{Graphs of groups and Bass--Serre trees}\label{subsec:bass-serre-background}

A \emph{graph of groups} $\mathcal G_\Gamma$ consists of a connected graph $\Gamma$, a group $G_v$ for each vertex $v$, and a group $A_e$ for each edge $e$. Write $V(\Gamma)$ and $E(\Gamma)$ for the vertex and edge sets and $s,t\colon E(\Gamma)\to V(\Gamma)$ for the source and target. The data include two injective homomorphisms for every $e\in E(\Gamma)$.
\begin{equation}\label{eq:edge-embeddings}
 G_{s(e)}\xleftarrow{\iota_e^s} A_e \xrightarrow{\iota_e^t}G_{t(e)}.
\end{equation}
The edge set has a fixed-point-free involution $e\mapsto\bar e$ interchanging source and target. We require $A_{\bar e}=A_e$, $\iota_{\bar e}^s=\iota_e^t$, and $\iota_{\bar e}^t=\iota_e^s$.
 
 A \emph{labelled path} from a vertex $w_0$ to a vertex $w_n$  is an edge path with a label $a_i\in G_{w_i}$ at each vertex along the path: \[
 \begin{tikzcd}[column sep=large]
  \underset{a_0}{w_0} \arrow[r, "e_1"] &
  \underset{a_1}{w_1} \arrow[r, "e_2"] &
  \cdots \arrow[r, "e_{n-1}"] &
  \underset{a_{n-1}}{w_{n-1}} \arrow[r, "e_n"] &
  \underset{a_n}{w_n}
 \end{tikzcd}
\]
For $e\colon v\to w$, $a\in G_v$ and $h\in A_e$, the following replacements generate the equivalence relation on labelled paths.  \begin{equation}\label{eq:path-relations}
 \begin{tikzcd}
  \underset{a\iota_e^s(h)}{v} \arrow[r, "e"] &
  \underset{b}{w} \arrow[r, phantom, "\sim" description] &
  \underset{a}{v} \arrow[r, "e"] &
  \underset{\iota_e^t(h)b}{w}
 \end{tikzcd}
 \qquad
 \begin{tikzcd}
  \underset{a}{v} \arrow[r, "e"] &
  \underset{\iota_e^t(h)}{w} \arrow[r, "\bar e"] &
  \underset{b}{v} \arrow[r, phantom, "\sim" description] &
  \underset{a\iota_e^s(h)b}{v}
 \end{tikzcd}
\end{equation}
Fix a base vertex $v_0$ and   define the fundamental group $G\coloneqq\pi_1(\mathcal G_\Gamma,v_0)$ to be the group of equivalence classes of labelled loops at $v_0$. Multiplication concatenates loops and multiplies the labels at the join. The identity is the length-zero path labelled by $1$, and inversion reverses the path and inverts the labels. The isomorphism type is independent of the base vertex \cite[Chapter~I, \S 5]{Serre}.

The \emph{Bass--Serre tree} $T$ associated to the graph of groups $\mathcal G_\Gamma$ comes with a graph map $\pi\colon T\to\Gamma$. \uli{A vertex over $v$ is an equivalence class of labelled paths from $v_0$ to $v$ under \eqref{eq:path-relations}, taken modulo right multiplication by $G_v$.} \uli{An edge over $e$ is an equivalence class of labelled paths $p$ from $v_0$ to $s(e)$ under \eqref{eq:path-relations}, taken modulo right multiplication by $\iota_e^s(A_e)$.} Its endpoints are represented by $p$ and $pe$, where $pe$ appends $e$ with terminal label $1$. Its reverse is represented by $pe$ over $\bar e$. These rules respect the quotients by \eqref{eq:path-relations}.

The group $G$ acts without inversions on $T$ by concatenating labelled loops on the left.   The map $\pi$ identifies $G\backslash T$ with $\Gamma$ \cite[Chapter~I, \S 5]{Serre}. The stabilizer of the vertex represented by a path $p$ to $v$ is the image of
\begin{equation}\label{eq:vertex-stabilizer}
 G_v\hookrightarrow G,\qquad a\longmapsto[pap^{-1}].
\end{equation}
\uli{Bass--Serre theory shows that $T$ is a tree and that the vertex-group homomorphism \eqref{eq:vertex-stabilizer} is injective \cite[Chapter~I, \S 5]{Serre}.}

A single edge joining two vertices gives the amalgamated free product $G_1*_{A_e}G_2$. A single vertex with one loop gives the HNN extension along the two edge embeddings, with stable letter the loop labelled by identities.

\subsection{Light global anima and localizing motives}\label{subsec:motivic-background}

Write $\mathrm{Ani}$ for the category of anima and $\mathrm{LGlo}$ for its full subcategory of connected $\aleph_1$-compact anima. We define the category of \emph{light global anima} to be the presheaf category
\begin{equation}\label{eq:light-global-anima}
  \operatorname{PSh}(\mathrm{LGlo})\coloneqq\Fun(\mathrm{LGlo}^{\mathrm{op}},\mathrm{Ani}).
\end{equation}
A light global category is a category-valued presheaf on $\mathrm{LGlo}$ \cite[Definition~1.37 and Convention~1.39]{Duenzinger}. We view an anima $X$ as a light global anima via $\Map_{\mathrm{Ani}}(-,X)|_{\mathrm{LGlo}}$. In particular, we use $BG$ for the classifying anima of a discrete group in both settings.

Write $\Prd$ for the category of dualizable presentable stable categories and strongly continuous functors.   A bifibre sequence in $\Prd$ is a fully faithful inclusion followed by a localization with the indicated kernel. Such sequences in $\Fun(A,\Prd)$ are detected pointwise \cite[Recollection~2.2 and Definitions~2.4 and~2.6]{Duenzinger}.

For an anima $A$, define the presentably symmetric monoidal stable $\infty$-category $\Mot(A)$ as the target of the universal finitary localizing invariant
\begin{equation}\label{eq:universal-localizing-invariant}
 \U^A\colon\Fun(A,\Prd)\longrightarrow\Mot(A).
\end{equation}
For every stable presentable category $\mathcal D$, precomposition with $\U^A$ gives an equivalence \cite[Definition~2.6 and Theorem~2.17]{Duenzinger}
\begin{equation}\label{eq:localizing-universal-property}
 (\U^A)^*\colon\Fun^{\mathrm L}\bigl(\Mot(A),\mathcal D\bigr)
 \xrightarrow{\sim}
 \Fun_{\mathrm{loc}}^{\mathrm{fin}}\bigl(\Fun(A,\Prd),\mathcal D\bigr).
\end{equation}
Here $\Fun^{\mathrm L}$ denotes the full subcategory of colimit-preserving functors, and $\Fun_{\mathrm{loc}}^{\mathrm{fin}}$ the full subcategory of functors that preserve zero and filtered colimits and send bifibre sequences to cofibre sequences.

For a map of anima $f\colon A\to B$, precomposition $\Fun(B,\Prd)\to\Fun(A,\Prd)$ preserves bifibre sequences and filtered colimits. It induces restriction $f^*\colon\Mot(B)\to\Mot(A)$ by \eqref{eq:localizing-universal-property}.

For a light global anima $X$, define its category of motives by the limit of the categories \eqref{eq:universal-localizing-invariant} over its representable terms.
\begin{equation}\label{eq:motives-limit}
 \Mot(X)\coloneqq
 \lim_{(A\to X)\in(\mathrm{LGlo}_{/X})^{\mathrm{op}}}\Mot(A),
\end{equation}
Here $\mathrm{LGlo}_{/X}$ is the category of maps to $X$ from representables and the transition functors are restrictions. An object of \eqref{eq:motives-limit} consists of motives over these representables with coherent equivalences under restriction. This extension sends colimits of light global anima to limits of categories \cite[Definition~2.39 and Convention~2.40]{Duenzinger}. \uli{For an ordinary anima $A$ viewed as a light global anima as above, we use the identification of \eqref{eq:motives-limit} with the category $\Mot(A)$ of \eqref{eq:universal-localizing-invariant} \cite[\S 2]{Duenzinger}.}

For a map $f\colon X\to Y$ of light global anima, pullback reindexes the compatible families in \eqref{eq:motives-limit} by composition with $f$. It has a left adjoint $f_!$ \cite[Propositions~1.50 and~2.42]{Duenzinger}.
\begin{equation}\label{eq:motivic-adjunction}
 f_!\colon\Mot(X)\leftrightarrows\Mot(Y)\colon f^*.
\end{equation}
For maps of anima, the adjunction is induced by left Kan extension and precomposition on the functor categories. 

Let $G$ be a discrete group. The category of \emph{light global $G$-anima} is the slice category
\begin{equation}\label{eq:light-global-G-anima}
  \operatorname{PSh}(\mathrm{LGlo})_{/BG}.
\end{equation}

For a discrete $G$-set $S$, write $S_{/G}\to BG$ for its action groupoid viewed as a light global $G$-anima. 
Let $\cF$ be a family of subgroups, closed under conjugation and passage to subgroups. Write $\operatorname{Or}_{\cF}(G)$ for the category of transitive $G$-sets with stabilizers in $\cF$ and $G$-equivariant maps. Define the light global $G$-anima $\mu_{\cF}\colon E_{\cF}G\to BG$ by
\begin{equation}\label{eq:family-orbit-colimit}
 (E_{\cF}G\xrightarrow{\mu_{\cF}}BG)
 \coloneqq \underset{S\in\operatorname{Or}_{\cF}(G)}{\operatorname{colim}}(S_{/G}\to BG)
\end{equation}
in the category of light global $G$-anima \cite[Construction~3.31 and Observation~3.35]{Duenzinger}.

By \eqref{eq:motives-limit}, the orbit presentation gives
\begin{equation}\label{eq:family-motives-limit}
 \Mot(E_{\cF}G)\simeq
 \lim_{S\in\operatorname{Or}_{\cF}(G)^{\mathrm{op}}}\Mot(S_{/G}).
\end{equation}
The functor $\mu_{\cF}^*$ takes a motive to its compatible restrictions in \eqref{eq:family-motives-limit}. Its left adjoint $(\mu_{\cF})_!$ is the categorical assembly functor \eqref{eq:categorical-assembly}, which is fully faithful by \cite[Proposition~4.4]{Duenzinger}.  
%
For $H\in\cF$, let $i_H\colon BH\to BG$ be induced by inclusion. The images of the induction functors $(i_H)_!\colon\Mot(BH)\to\Mot(BG)$ generate the image of $(\mu_{\cF})_!$ under colimits.

Write $\Mot^G\coloneqq\Mot(BG)$ and $\U^G\colon\Fun(BG,\Prd)\to\Mot^G$ for \eqref{eq:universal-localizing-invariant} at $BG$. The tensor unit is $\one_G\simeq\U^G(\Sp)$ for the trivial $G$-action on $\Sp$.

By \cite[Proposition~4.25(8)]{Duenzinger}, the functor \eqref{eq:categorical-assembly} is strongly split injective exactly when its counit on the unit
\begin{equation}\label{eq:assembly-counit}
 \alpha_{\cF}\coloneqq\epsilon_{\cF}(\one_G)\colon(\mu_{\cF})_!\mu_{\cF}^*\one_G\longrightarrow\one_G
\end{equation}
has a left inverse $\beta_{\cF}\colon\one_G\to(\mu_{\cF})_!\mu_{\cF}^*\one_G$. Given such a left inverse, define the motivic $\gamma$-element by
\begin{equation}\label{eq:gamma-family}
 \gamma_{\cF}\coloneqq\alpha_{\cF}\circ\beta_{\cF}\colon\one_G\longrightarrow\one_G .
\end{equation}
The equivalence $\beta_{\cF}\circ\alpha_{\cF}\simeq\mathrm{id}$ makes \eqref{eq:gamma-family} idempotent.

Let $Y$ be a space or a topological stack with $G$-action. Assume in addition that the category of spectral sheaves $\Sh(Y;\Sp)$ is dualizable as a presentable stable category. With its induced $G$-action, it then defines an object of $\Fun(BG,\Prd)$. Define its motive by
\begin{equation}\label{eq:motive}
 M_G(Y)\coloneqq\U^G\bigl(\Sh(Y;\Sp)\bigr)\in\Mot^G.
\end{equation}
If $Y$ is a locally compact Hausdorff space, then $\Sh(Y;\Sp)$ is dualizable by Efimov \cite[Example~2.27]{Efimov}.
Let $\mathcal H$ be an ample groupoid with unit space $X$. Then $\Sh([\mathcal H];\Sp)$ is compactly generated and hence dualizable.

In order to see this, write $u\colon X\to[\mathcal H]$ for the unit atlas. By \uli{\cite[Proposition~3.6]{Steinberg}}, $X$ is locally compact Hausdorff and has a basis of compact open subsets. For every compact open $U\subseteq X$, write $j_U\colon U\hookrightarrow X$ for the inclusion and $\mathbb S_U$ for the constant sphere sheaf on $U$. The sheaves $(j_U)_!\mathbb S_U$ are compact generators of $\Sh(X;\Sp)$ \cite[Corollary~10.18]{Efimov}. The \'etale atlas induces an adjunction $u_!\dashv u^*$ between $\Sh(X;\Sp)$ and $\Sh([\mathcal H];\Sp)$; the right adjoint $u^*$ preserves colimits and is conservative because it forgets the groupoid-equivariant structure. By adjunction, mapping out of $u_!(j_U)_!\mathbb S_U$ computes $\Omega^\infty\Gamma(U,u^*(-))$. Thus these objects are compact and generate $\Sh([\mathcal H];\Sp)$, as asserted.

To induce maps on motives, we want the sheaf operations to be morphisms in $\Prd$. For a map $f\colon Y\to Z$ of locally compact Hausdorff spaces, $f^*$ has this property when $f$ is proper \cite[Lemma~6.3 and Remark~6.6]{Volpe}, and $f_!$ has it when $f$ is a local homeomorphism \cite[Theorem~1.5 and Lemma~3.18]{Volpe}. For maps of quotient stacks of \'etale groupoids, the corresponding conditions are that $f$ be representable and proper for $f^*$, and a representable local homeomorphism for $f_!$ \uli{\cite{GlaeserSantamaria}}. \uli{Indeed, the right adjoint of $f_!$ is $f^*$, which preserves colimits. For representable proper $f$, proper base change along \'etale atlases identifies the right adjoint $f_*$ of $f^*$ with $f_!$ after descent. Hence $f_*$ preserves colimits as well \cite[Lemma~6.3 and Proposition~6.9]{Volpe}.}
For a discrete $G$-set $Y$, the equivalence $\Sh(Y;\Sp)\simeq\Fun(Y,\Sp)$ carries the action to the permutation action, and $M_G(*)\simeq\one_G$. For a map of discrete $G$-sets, $f_!$ takes coproducts along the fibres. We use the same notation for the strongly continuous $G$-equivariant functors and the maps they induce on motives.

For a light global $G$-anima $p\colon X\to BG$, write
\begin{equation}\label{eq:light-global-motive}
 M_G(X)\coloneqq p_!p^*\one_G\in\Mot^G.
\end{equation}
For a map $f\colon X\to X'$ over $BG$, with $p'\colon X'\to BG$ and $p=p'\circ f$, the counit of $f_!\dashv f^*$ induces $M_G(X)\to M_G(X')$. \uli{For a discrete $G$-set $S$, the two definitions agree in the form $M_G(S_{/G})\simeq M_G(S)$. Indeed, left Kan extension along $S_{/G}\to BG$ gives $\Fun(S,\Sp)$, and a map of $G$-sets induces fibrewise coproducts on both sides.}

\section{The Dirac map}\label{sec:dirac}

Fix a discrete group $G$ acting without inversions on a nonempty tree $T$ as in Theorem~\ref{thm:tree}. Write $V$ for its vertex set. The edge set of $T$ contains two elements $e$ and $\bar e$ for each geometric edge, one for each direction. A $G$-invariant \emph{orientation} is a $G$-invariant subset of the edge set containing exactly one element of each pair $\{e,\bar e\}$. Such an orientation exists precisely when the action is without inversions. 
Choose such an orientation $E$ and write $s,t\colon E\to V$ for the source and target maps. 

For the family $\cF_T$ of subgroups fixing a vertex, write \[\mu\coloneqq\mu_{\cF_T}\colon E_{\cF_T}G\to BG\] \uli{for the map defined in \eqref{eq:family-orbit-colimit}.}

Define the cellular motive $P_T$ by the cofibre sequence
\begin{equation}\label{eq:cell}
 M_G(E)\xrightarrow{t_!-s_!}M_G(V)\xrightarrow{c}P_T
    \xrightarrow{\delta_T}\Sigma M_G(E).
\end{equation}
Write $\pi_V\colon V\to *$ for the projection. \uli{Define the cellular model $\alpha\colon P_T\to\one_G$ of the Dirac map for the family $\cF_T$ by the dotted arrow in} \begin{equation}\label{eq:dirac-lift}
\begin{tikzcd}
 M_G(E)\arrow[r,"t_!-s_!"]\arrow[d] & M_G(V)\arrow[d,"c"]\arrow[ddr,"\pi_{V!}"] & \\
 0\arrow[r]\arrow[drr] & P_T\arrow[dr,dotted,"\alpha"]\arrow[ul,phantom,"\ulcorner",very near start] & \\
 & & \one_G.
\end{tikzcd}
\end{equation}
The equality $\pi_V\circ t=\pi_V\circ s$ induces the equivalence $\pi_{V!}\circ(t_!-s_!)\simeq 0$ that fills the square with vertices $M_G(E)$, $M_G(V)$, $0$, and $\one_G$ in \eqref{eq:dirac-lift}.

Define $Y\to BG$ to be the realization of $T$ as a light global $G$-anima, given by the following pushout of the two endpoint maps and the fold.
\begin{equation}\label{eq:tree-pushout}
\begin{tikzcd}
 E_{/G}\sqcup E_{/G}\arrow[r,"{(t,s)}"]\arrow[d,"\mathrm{fold}"'] &
 V_{/G}\arrow[d]\\
 E_{/G}\arrow[r] & Y\arrow[ul,phantom,"\ulcorner",very near start].
\end{tikzcd}
\end{equation}
We use Lemmas~\ref{lem:action-groupoid-fibre} and~\ref{lem:family-fibre} to show in Lemma~\ref{lem:tree-model} that $Y$ is a model for $E_{\cF_T}G$ over $BG$.
\uli{A test anima is an object $A\in\mathrm{LGlo}$.} For a discrete $G$-set $S$, the following \uli{lemma} characterizes the fibre of $S_{/G}\to BG$ in light global $G$-anima. 
\begin{lemma}\label{lem:action-groupoid-fibre}
For any map $a\colon A\to BG$ from a connected test anima, there is \uli{a natural equivalence}
\[
 \uli{\operatorname{fib}_a\bigl(S_{/G}(A)\to BG(A)\bigr)\simeq\Gamma(A,a^*S).}
\]
\uli{After choosing a base point of $A$ and an identification of the fibre of $a^*S$ there with $S$, the section anima identifies with $S^H$, where $H\leq G$ is the image of the resulting homomorphism $\pi_1(A)\to G$. The equivalence with the section anima is natural in $S$ and under precomposition of test maps.}
\end{lemma}
\begin{proof}
Under the equivalence between anima over $BG$ and $G$-anima \cite[Observation~3.13]{Duenzinger}, the pullback of $S_{/G}$ along $a$ corresponds to the local system $a^*S$ of sets on $A$. The fibre over $a$ is the anima of sections of that pullback. \uli{Since $A$ is connected and the local system takes values in sets, a choice of base point identifies its sections with the monodromy-invariant elements $S^H$.} Pullback of local systems and passage to sections give the stated naturality.
\end{proof}

Fix a family $\cF$ of subgroups of $G$, closed under conjugation and passage to subgroups, and recall the map $\mu_{\cF}\colon E_{\cF}G\to BG$ from \eqref{eq:family-orbit-colimit}.

\begin{lemma}\label{lem:family-fibre}
A light global $G$-anima $p\colon X\to BG$ is equivalent to $E_{\cF}G$ over $BG$ if and only if, for every map $a\colon A\to BG$ from a connected test anima, the fibre of $p(A)$ over $a$ is contractible when the image of $\pi_1(a)$ belongs to $\cF$ and empty otherwise.
\end{lemma}
\begin{proof}
Let $a\colon A\to BG$ be a test map and let $H$ be the image of $\pi_1(a)$, up to conjugacy. Evaluation at $A$ and passage to the fibre over $a$ preserve colimits by pointwise computation and stability under base change, respectively. 
Applying Lemma~\ref{lem:action-groupoid-fibre} to the terms of \eqref{eq:family-orbit-colimit} gives
\begin{equation}\label{eq:family-fibre-calculation}
 \operatorname{fib}_a\bigl(\mu_{\cF}(A)\bigr)
 \simeq \underset{S\in\operatorname{Or}_{\cF}(G)}{\operatorname{colim}} S^H
 \simeq \underset{S\in\operatorname{Or}_{\cF}(G)}{\operatorname{colim}} \Map_G(G/H,S)
 \simeq \bigl|\operatorname{Or}_{\cF}(G)_{G/H\,/}\bigr|.
\end{equation}
\uli{The last equivalence in \eqref{eq:family-fibre-calculation} identifies the colimit with the realization of the category of elements of $\Map_G(G/H,-)$, namely $\operatorname{Or}_{\cF}(G)_{G/H\,/}$.}
Thus $\operatorname{fib}_a(\mu_{\cF}(A))$ is contractible if $H\in\cF$, since $\mathrm{id}_{G/H}$ is initial, and empty otherwise.

Conversely, suppose $p$ satisfies the fibre condition. Over each test point $a$, the fibre of $X\times_{BG}E_{\cF}G$ is the product of the two fibres, which are either both contractible or both empty. The two projections are therefore equivalences on every evaluated fibre, hence equivalences of light global $G$-anima.
\end{proof}

\begin{lemma}\label{lem:tree-model}
The pushout $Y$ in \eqref{eq:tree-pushout} is a model for $E_{\cF_T}G$ over $BG$.
\end{lemma}
\begin{proof}
Let $a\colon A\to BG$ be a test map and let $H$ be the image of $\pi_1(a)$. As in the proof of Lemma~\ref{lem:family-fibre}, evaluation at $A$ and passage to the fibre over $a$ preserve the pushout \eqref{eq:tree-pushout}. Lemma~\ref{lem:action-groupoid-fibre} identifies the resulting square in anima with
\begin{equation}\label{eq:fixed-tree-pushout}
\begin{tikzcd}
 E^H\sqcup E^H\arrow[r,"{(t|_{E^H},s|_{E^H})}"]\arrow[d,"\mathrm{fold}"'] &
 V^H\arrow[d]\\
 E^H\arrow[r] &
 \operatorname{fib}_a\bigl(Y(A)\to BG(A)\bigr)
   \arrow[ul,phantom,"\ulcorner",very near start].
\end{tikzcd}
\end{equation}
The pushout \eqref{eq:fixed-tree-pushout} identifies the fibre with the realization of the fixed graph $T^H$.

If $H$ fixes a vertex, the path between any two fixed vertices is fixed pointwise, so $T^H$ is a tree. Otherwise $T^H$ is empty. The fibre criterion of Lemma~\ref{lem:family-fibre} gives $Y\simeq E_{\cF_T}G$ over $BG$.
\end{proof}

\begin{lemma}\label{lem:dirac-assembly}
There is an equivalence in the slice category $\Mot^G_{/\one_G}$ given by
\begin{equation}\label{eq:assembly}
 \bigl(P_T\xrightarrow{\alpha}\one_G\bigr)
 \simeq
 \bigl(\mu_!\mu^*\one_G\xrightarrow{\alpha_{\cF_T}}\one_G\bigr),
\end{equation}
where $\alpha_{\cF_T}$ is the assembly counit at the unit from \eqref{eq:assembly-counit}.
\end{lemma}
\begin{proof} By Lemma~\ref{lem:tree-model} we can 
use $Y\to BG$ to define  $\mu$. By \eqref{eq:motives-limit}, the pushout \eqref{eq:tree-pushout} gives the pullback
\begin{equation}\label{eq:tree-motive-category-pullback}
 \Mot(Y)\simeq\Mot(V_{/G})\times_{\Mot((E\sqcup E)_{/G})}\Mot(E_{/G}).
\end{equation}
Write $p_S\colon S_{/G}\to BG$ for the projection for $S$ in $\{V,E,E\sqcup E\}$. For $N\in\Mot^G$, we obtain
\[
\begin{gathered}
 \Map_{\Mot^G}(\mu_!\mu^*\one_G,N)
 \simeq \Map_{\Mot(Y)}(\mu^*\one_G,\mu^*N) \\
 \simeq \Map_{\Mot(V_{/G})}(p_V^*\one_G,p_V^*N)
 \mathop{\times}_{\Map_{\Mot((E\sqcup E)_{/G})}(p_{E\sqcup E}^*\one_G,p_{E\sqcup E}^*N)}
 \Map_{\Mot(E_{/G})}(p_E^*\one_G,p_E^*N)\\
 \simeq \Map_{\Mot^G}(M_G(V),N)
 \mathop{\times}_{\Map_{\Mot^G}(M_G(E)\oplus M_G(E),N)}
 \Map_{\Mot^G}(M_G(E),N),
\end{gathered}
\]
invoking \eqref{eq:light-global-motive} for $p_{S}$ in place of $p$ for the last equivalence.
This gives the pushout square in $\Mot^{G}$ on the lower left of the following diagram of vertical fibre sequences.
\begin{equation}\label{eq:motives-pushout}
\begin{tikzcd}[row sep=large]
 M_G(E)\arrow[r,equal]\arrow[d,"{(\mathrm{id},-\mathrm{id})}"']
 & M_G(E)\arrow[d,"t_!-s_!"] \\
 M_G(E)\oplus M_G(E)\arrow[r,"{(t_!,s_!)}"]\arrow[d,"\mathrm{fold}"']
 & M_G(V)\arrow[d,"c"] \\
 M_G(E)\arrow[r] & \mu_!\mu^*\one_G\simeq P_T\arrow[ul,phantom,"\ulcorner",very near start]
 \arrow[dr,"\alpha\simeq \alpha_{\cF_T}"]\\
 && \one_G.
\end{tikzcd}
\end{equation}
  The  lower pushout square in \eqref{eq:motives-pushout} therefore identifies $\mu_!\mu^*\one_G$ with the cofibre of $t_!-s_!$ in \eqref{eq:cell}.

The maps $M_G(V)\to\one_G$ and $M_G(E)\to\one_G$ induced by projection to $*$ are adjoint to the restrictions of $\mathrm{id}_{\mu^*\one_G}$. Hence the map they induce from the pushout is the counit. Their agreement on $M_G(E\sqcup E)$ comes from $\pi_V\circ t=\pi_V\circ s$, the same equality that defines $\alpha$ in \eqref{eq:dirac-lift}.
\end{proof}

\section{Compactifications and endpoint functors}\label{sec:endpoint-functors}

Choose a vertex $p\in V$ as a root of $T$. Write $E_p^+$ for the set of edges $e$ in $E$ such that $p$ lies on the target side of $e$, i.e.,  in the component of $T\setminus e^\circ$ containing $t(e)$, where $e^\circ$ is the open edge. Write $E_p^-\coloneqq E\setminus E_p^+$. Define the \emph{two-point compactification} of $E$ by $\hat{E}\coloneqq E\sqcup\{+,-\}$, with all edges isolated and with basic neighbourhoods of $\pm$ given by $\{\pm\}$ together with a cofinite subset of $E_p^\pm$. \uli{If $E_p^+$ or $E_p^-$ is finite, the corresponding added point is isolated, so $E$ need not be dense in $\hat E$.} Write $\hat{E}_p^\pm\coloneqq E_p^\pm\sqcup\{\pm\}$ for the two compact clopen subsets. Changing the root changes the partition only along the finite path between the roots, so the topology is independent of $p$. Since $gE_p^\pm=E_{gp}^\pm$ for $g\in G$, the action on $E$ extends to the compact zero-dimensional Hausdorff space $\hat{E}$ by fixing $+$ and $-$.

Write $\hat{E}^+\coloneqq \hat{E}\setminus\{-\}$. Write $j\colon E\hookrightarrow \hat{E}^+$ and $i_+\colon\{+\}\hookrightarrow \hat{E}^+$ for the open and closed inclusions. Applying $\U^G$ to the open--closed sheaf localization gives the cofibre sequence in $\Mot^G$
\begin{equation}\label{eq:plus}
 M_G(E)\xrightarrow{j_!}M_G(\hat{E}^+)
    \xrightarrow{i_+^*}\one_G\xrightarrow{\delta_+}\Sigma M_G(E).
\end{equation}
Here we use the localization and recollement for spectral sheaves \cite[Theorem~4.4 and Remarks~4.10--4.11]{Volpe}. The use of a single boundary point in this localization is as in D\"unzinger's construction for the translation action on the line \cite[Equation~(6.4) and Theorem~6.1]{Duenzinger}.

Define the discrete $G$-set
\[
 D\coloneqq \bigl\{(v,w)\in V\times V\mid v=w\text{ or }v\text{ and }w\text{ are adjacent in }T\bigr\}
\]
with the diagonal $G$-action. Write $D_v$ for the fibre over $v$ of the first projection $D\to V$. A block-preserving permutation of $D$ is a bijection $f:D\to D$ such that $f(D_{v})=D_{v}$ for all $v\in V$.
 Every bijection $f$ extends to a homeomorphism $\widehat f$ of the Stone--\v{C}ech compactification $\widehat D$.

Define the groupoid $\cG$ to have object set $\widehat D$. An arrow from $x$ to $y$ is a germ $[\widehat f]_x$ of a block-preserving permutation with $\widehat f(x)=y$. Two representatives define the same germ at $x$ if they agree on an open neighbourhood of $x$. 

Give the object set its Stone--\v{C}ech topology and define the topology on the arrow set by the basis
\begin{equation}\label{eq:germ-basis}
 \bigl\{\,[\widehat f]_x \mid x\in U\,\bigr\},
 \qquad f\text{ a block-preserving permutation of }D,\quad U\subseteq\widehat D\text{ open}.
\end{equation}
In order to see that \eqref{eq:germ-basis} is a basis, first note that every germ belongs to such a set. If a germ lies in two such sets, the two representatives agree on an open neighbourhood of its source contained in both domains. The set in \eqref{eq:germ-basis} over this neighbourhood contains the germ and is contained in the intersection.

This construction is related to the Stone--\v{C}ech extension of discrete groupoids of Matsnev and Resende \cite[Theorem~4.3]{MatsnevResende}.

\begin{lemma}\label{lem:germ-groupoid}
The groupoid $\cG$ is \'{e}tale with Hausdorff arrow space. Its topology has a basis of compact open bisections, so $\cG$ is ample in the sense of Paterson \cite{Paterson}; see also \uli{\cite[Definition~3.5]{Steinberg}}.
\end{lemma}
\begin{proof}
With this topology, $\cG$ is a topological groupoid. The source and target identify each basic open \eqref{eq:germ-basis} homeomorphically with $U$ and $\widehat f(U)$, respectively. Thus $\cG$ is \'{e}tale, and taking $U$ compact clopen gives a basis of compact open bisections.

Distinct sources can be separated by disjoint open sets in $\widehat D$. For two distinct germs at the same source, let $A\subseteq D$ be the agreement set of their representatives. By density of $D$ and continuity of the extensions, the germs agree exactly on the clopen closure $\widehat A$. Restricting the two basic bisections to $\widehat D\setminus\widehat A$ gives disjoint neighbourhoods of the germs.
\end{proof}

For $g\in G$, the action on $\widehat D$ and conjugation on the block-preserving permutations send the germ $[\widehat f]_x$ to $[\widehat{gfg^{-1}}]_{gx}$. This carries the basic open bisection \eqref{eq:germ-basis} for $f$ and $U$ to the one for $gfg^{-1}$ and $gU$, so $G$ acts on $\cG$ by topological groupoid automorphisms.
The invariant open part on $D$ is the disjoint union of the pair groupoids on the fibres $D_v$. 
Write $\partial\cG$ for the groupoid on $\partial D\coloneqq\widehat D\setminus D$.

Write $[\cG]$ for the topological quotient stack presented by $\cG$, and $u\colon\widehat D\to[\cG]$ for its unit atlas. Pushforward along the atlas $u_!\colon\Sh(\widehat D;\Sp)\to\Sh([\cG];\Sp)$ is left adjoint to pullback $u^*$, which preserves colimits. Write $j_{[\cG]}\colon[\cG|_D]\hookrightarrow[\cG]$ and $i_{[\partial\cG]}\colon[\partial\cG]\hookrightarrow[\cG]$ for the open and closed inclusions. The projection of each pair groupoid to its vertex induces the equivalence of stacks $\lambda\colon[\cG|_D]\to V$.

The \'etale groupoids $\cG$ and $\partial\cG$ have profinite unit spaces $\widehat D$ and $\partial D$, respectively. Thus the sheaf categories on $[\cG]$ and $[\partial\cG]$ are dualizable by Section~\ref{subsec:motivic-background}. Open--closed localization is natural under pullback along \'{e}tale maps from spaces to the quotient stacks, so it descends to these stacks. Applying $\U^G$ and using $\lambda^*$ to identify the open term gives
\begin{equation}\label{eq:controlled}
 M_G(V)\xrightarrow{j_{[\cG]!}\circ\lambda^*}M_G([\cG])
 \xrightarrow{i_{[\partial\cG]}^*}M_G([\partial\cG])
 \xrightarrow{\partial_{\cG}}\Sigma M_G(V).
\end{equation}

Define continuous maps $\sigma_0,\sigma_1\colon D\to \hat{E}$ by
\begin{equation}\label{eq:labels}
\begin{array}{cc|cc}
 (v,w) & \text{edge in } E & \sigma_0(v,w) & \sigma_1(v,w)\\ \hline
 (v,v) & & + & -\\
 (v,w) & w\xrightarrow{e}v & e & +\\
 (v,w) & v\xrightarrow{e}w & - & e
\end{array}
\end{equation}
The maps $\sigma_i$ are $G$-equivariant by invariance of the orientation, so their Stone--\v{C}ech extensions $\widehat\sigma_i\colon\widehat D\to \hat{E}$ are $G$-equivariant. Each $e\in E$ is isolated, so by density $\widehat\sigma_i^{-1}(e)$ is the closure of the singleton $\sigma_i^{-1}(e)$ from \eqref{eq:labels}. Thus the extensions send $\partial D$ to $\{+,-\}$. Write $k\colon \hat{E}^+\hookrightarrow \hat{E}$ for the open inclusion and  set $j_E\coloneqq k\circ j\colon E\hookrightarrow\hat E$.

   Write $u_D\colon D\to[\cG|_D]$ and $u_{\partial D}\colon\partial D\to[\partial\cG]$ for the restricted atlases, and write $j_D\colon D\hookrightarrow\widehat D$ and $i_{\partial D}\colon\partial D\hookrightarrow\widehat D$ for the open and closed inclusions. The pullback square \eqref{eq:boundary-clopen-pullback} defines $C_i$, $\pi_i$ and $k_i$. The following diagram collects  these  $G$-equivariant  maps.
\begin{equation}\label{eq:overview}
\begin{tikzcd}[column sep=normal]
   E\arrow[rr,hook,"j"]\arrow[ddd,"\uli{t\ (i=0),\ s\ (i=1)}"']\arrow[drr,hook,"j_E"'] && \hat{E}^+\arrow[d,hook,"k"] & \{+\}\arrow[l,hook,"i_+"']\\
 & & \hat{E} & C_i\arrow[u,"\pi_i"]\arrow[d,hook,"k_i"]\\
 & D\arrow[r,hook,"j_D"]\arrow[ur,"\sigma_i"]\arrow[d,"u_D"'] & \widehat D\arrow[u,"\widehat\sigma_i"]\arrow[d,"u"]
    & \partial D\arrow[l,hook,"i_{\partial D}"']\arrow[d,"u_{\partial D}"]\\
 V & {[\cG|_D]}\arrow[l,"\lambda"']\arrow[r,hook,"j_{[\cG]}"'] &
 {[\cG]}\arrow[ul,phantom,"\lrcorner",very near start]\arrow[ur,phantom,"\llcorner",very near start] &
 {[\partial\cG]}\arrow[l,hook,"i_{[\partial\cG]}"] .
\end{tikzcd}
\end{equation}

Define the two equivariant functors
\begin{equation}\label{eq:endpoint-functors}
 F_i\coloneqq u_!\circ\widehat\sigma_i^*\circ k_!
    \colon\Sh(\hat{E}^+;\Sp)\longrightarrow\Sh([\cG];\Sp).
\end{equation}
The following two lemmas calculate the restrictions of \uli{$F_i$} along $j_{!}$ and their \uli{restriction} to the boundary along $i_{[\partial\cG]}^{*}$.
\begin{lemma}
There are natural equivalences of $G$-equivariant functors from $\Sh(E;\Sp)$ to $\Sh([\cG];\Sp)$
\begin{equation}\label{eq:interior-comparison}
 F_0\circ j_!\simeq j_{[\cG]!}\circ\lambda^*\circ t_!,
 \qquad
 F_1\circ j_!\simeq j_{[\cG]!}\circ\lambda^*\circ s_!.
\end{equation}
\end{lemma}

\begin{proof}
By \eqref{eq:labels}, the maps $\sigma_i$ induce bijections $\sigma_i^{-1}(E)\xrightarrow{\cong}E$. Write $a_i\colon E\hookrightarrow D$ for the inverse bijection followed by inclusion, so $a_0(e)=(t(e),s(e))$ and $a_1(e)=(s(e),t(e))$. Since $\widehat\sigma_i$ sends $\partial D$ to $\{+,-\}$, we have the pullback square
\begin{equation}\label{eq:interior-label-pullback}
\begin{tikzcd}
 E\arrow[r,hook,"j_D\circ a_i"]\arrow[d,equal,"\mathrm{id}_E"'] &
 \widehat D\arrow[d,"\widehat\sigma_i"]\\
 E\arrow[r,hook,"j_E"'] &
 \hat{E}\arrow[ul,phantom,"\lrcorner",very near start].
\end{tikzcd}
\end{equation}
The following diagram commutes
\begin{equation}\label{eq:interior-atlas-factorization}
\begin{tikzcd}
 E\arrow[r,hook,"a_i"]\arrow[d,"{t\ (i=0),\ s\ (i=1)}"'] &
 D\arrow[r,hook,"j_D"]\arrow[d,"u_D"] &
 \widehat D\arrow[d,"u"]\\
 V & {[\cG|_D]}\arrow[l,"\lambda"']\arrow[r,hook,"j_{[\cG]}"'] & {[\cG]}.
\end{tikzcd}
\end{equation}
  We obtain
\[
\begin{aligned}
 F_i\circ j_!
 &\overset{(1)}{\simeq} u_!\circ\widehat\sigma_i^*\circ j_{E!}\\
 &\overset{(2)}{\simeq} u_!\circ j_{D!}\circ a_{i!}\\
 &\overset{(3)}{\simeq} j_{[\cG]!}\circ u_{D!}\circ a_{i!}\\
 &\overset{(4)}{\simeq} j_{[\cG]!}\circ\lambda^*\circ\lambda_!\circ u_{D!}\circ a_{i!}\\
 &\overset{(5)}{\simeq}
 \begin{cases}
  j_{[\cG]!}\circ\lambda^*\circ t_! & \text{if }i=0,\\
  j_{[\cG]!}\circ\lambda^*\circ s_! & \text{if }i=1.
 \end{cases}
\end{aligned}
\]
Step (1) expands $F_i$ by \eqref{eq:endpoint-functors} and uses $k_!\circ j_!\simeq j_{E!}$. Step (2) uses base change along \eqref{eq:interior-label-pullback} and functoriality of pushforward. Step (3) uses the right square of \eqref{eq:interior-atlas-factorization}. Step (4) inserts $\lambda^*\circ\lambda_!\simeq\mathrm{id}$, since $\lambda$ is an equivalence. Step (5) uses the left square of \eqref{eq:interior-atlas-factorization} and functoriality of pushforward. All the constructions are natural and $G$-equivariant.
\end{proof}

\uli{Define $C_i$ and its inclusion $k_i$ by the pullback below, and write $\pi_i\colon C_i\to\{+\}$ for the constant map.}
\begin{equation}\label{eq:boundary-clopen-pullback}
\begin{tikzcd}
 C_i\arrow[r,"\uli{i_+\circ\pi_i}"]\arrow[d,hook,"k_i"'] & \uli{\hat{E}^+}\arrow[d,hook,"\uli{k}"]\\
 \partial D\arrow[r,"\widehat\sigma_i|_{\partial D}"'] &
 \hat{E}\arrow[ul,phantom,"\lrcorner",very near start].
\end{tikzcd}
\end{equation}
The map $\widehat\sigma_i|_{\partial D}$ takes values in the discrete subspace $\{+,-\}$, so $C_i$ is clopen in $\partial D$. Equivariance of $\widehat\sigma_i$ and the fact that $G$ fixes $+$ make $C_i$ $G$-invariant. 
Define
\begin{equation}\label{eq:boundary-functors}
 B_i\coloneqq (u_{\partial D})_!\circ(k_i)_!\circ\pi_i^*
   \colon\Sp\longrightarrow\Sh([\partial\cG];\Sp).
\end{equation}
Here $\Sp\simeq\Sh(\{+\};\Sp)$ has the trivial $G$-action. The maps $u_{\partial D}$, $k_i$ and $\pi_i$ are $G$-equivariant. The boundary atlas fits into the pullback square
\begin{equation}\label{eq:boundary-atlas}
\begin{tikzcd}
 \partial D\arrow[r,hook,"i_{\partial D}"]\arrow[d,"u_{\partial D}"'] & \widehat D\arrow[d,"u"]\\
 {[\partial\cG]}\arrow[r,hook,"i_{[\partial\cG]}"'] & {[\cG]}\arrow[ul,phantom,"\lrcorner",very near start].
\end{tikzcd}
\end{equation}

\begin{lemma}
For $i=0,1$, there is a natural equivalence of $G$-equivariant functors from $\Sh(\hat{E}^+;\Sp)$ to $\Sh([\partial\cG];\Sp)$
\[
 i_{[\partial\cG]}^*\circ F_i\simeq B_i\circ i_+^*.
\]
It induces the corresponding equivalence of maps on motives.
\end{lemma}

\begin{proof}
\begin{equation}\label{eq:boundary-comparison}
\begin{aligned}
 i_{[\partial\cG]}^*\circ F_i
 &\overset{\mathclap{(1)}}{\simeq} i_{[\partial\cG]}^*\circ u_!\circ\widehat\sigma_i^*\circ k_!\\
 &\overset{\mathclap{(2)}}{\simeq}
 (u_{\partial D})_!\circ i_{\partial D}^*\circ\widehat\sigma_i^*\circ k_!\\
 &\overset{\mathclap{(3)}}{\simeq} (u_{\partial D})_!\circ(\widehat\sigma_i|_{\partial D})^*\circ k_!\\
 &\overset{\mathclap{(4)}}{\simeq} \uli{(u_{\partial D})_!\circ(k_i)_!\circ\pi_i^*\circ i_+^*}\\
 &\overset{\mathclap{(5)}}{\simeq} \uli{B_i\circ i_+^*} .
\end{aligned}
\end{equation}
Step (1) expands $F_i$ by \eqref{eq:endpoint-functors}. Step (2) uses base change along \eqref{eq:boundary-atlas} to exchange restriction along $i_{[\partial\cG]}$ with pushforward along $u$. Step (3) uses  $\widehat\sigma_i\circ i_{\partial D}=\widehat\sigma_i|_{\partial D}$.
\uli{Step (4) applies base change to the pullback square \eqref{eq:boundary-clopen-pullback}, giving $(\widehat\sigma_i|_{\partial D})^*k_!\simeq(k_i)_!\pi_i^*i_+^*$. Step (5) uses the definition of $B_i$ in \eqref{eq:boundary-functors}.}
\end{proof}

\uli{Before applying $\U^G$ to the functors $F_i$ and $B_i$, we verify strong continuity using the criteria of Section~\ref{subsec:motivic-background}.} The open inclusions $j$, $k$, $j_{[\cG]}$ and $k_i$, the atlases $u$ and $u_{\partial D}$, and the maps of discrete spaces $s$ and $t$ are representable local homeomorphisms, so their pushforwards with proper support are strongly continuous. The maps $\widehat\sigma_i$ and $\pi_i$ are proper, since their sources are compact and their targets are Hausdorff; here $C_i$ is clopen in the compact space $\partial D$. The closed inclusions $i_+$ and $i_{[\partial\cG]}$ are also representable and proper, so their pullbacks are strongly continuous. Finally, $\lambda^*$ is an equivalence. In particular, the functors $F_i$ and $B_i$ of \eqref{eq:endpoint-functors} and \eqref{eq:boundary-functors} are strongly continuous.

Applying $\U^G$ to the sheaf localization sequences and the equivalences \eqref{eq:interior-comparison} and \eqref{eq:boundary-comparison} gives the following two maps of fibre sequences from \eqref{eq:plus} to \eqref{eq:controlled}, with $i=0$ corresponding to $t$ and $i=1$ to $s$.
\begin{equation}\label{eq:localization-comparison}
\begin{tikzcd}[column sep=normal]
 M_G(E)\arrow[r,"j_!"]\arrow[d,"{t_!,\,s_!}"'] &
 M_G(\hat{E}^+)\arrow[r,"i_+^*"]\arrow[d,"F_i"] &
 \one_G\arrow[r,"\delta_+"]\arrow[d,"B_i"] &
 \Sigma M_G(E)\arrow[d,"{\Sigma t_!,\,\Sigma s_!}"]\\
 M_G(V)\arrow[r,"j_{[\cG]!}\circ\lambda^*"'] & M_G([\cG])\arrow[r,"i_{[\partial\cG]}^*"'] &
 M_G([\partial\cG])\arrow[r,"\partial_{\cG}"'] & \Sigma M_G(V).
\end{tikzcd}
\end{equation}
\uli{The square of connecting maps in \eqref{eq:localization-comparison} follows from the pasting law for base change: the pullback squares underlying \eqref{eq:interior-comparison} and \eqref{eq:boundary-comparison} give the same empty outer pullback $\partial D\times_{\hat E}E=\varnothing$, so the localization nullhomotopies agree.}

\section{The boundary comparison and the candidate dual Dirac map}

For a root $p\in V$, define $T_p\colon D\to D$ on each fibre $D_v$ with $v\ne p$ by the transposition $(v,v)\longleftrightarrow(v,w)$, where $w$ is the neighbour of $v$ on the path from $v$ to $p$. On $D_p$ it is the identity. This is an involutive block-preserving permutation. Write $\widehat T_p\colon\widehat D\to\widehat D$ for its Stone--\v{C}ech extension. Define the boundary bisection $[\widehat T_p]\colon\partial D\to(\partial\cG)_1$ associated to $T_p$ by sending each point $x\in\partial D$ to the germ of $\widehat T_p$ at $x$. It is a section of the source map and induces the homeomorphism $\widehat T_p|_{\partial D}\colon\partial D\to\partial D$.

When the root changes, the transposition can change only in fibres over vertices on the finite path between the roots, and at most three pairs are affected in each such fibre. The permutations thus differ at only finitely many points of $D$, so their germs agree on $\partial D$. Thus $[\widehat T_p]$ is independent of the root. Since $gT_pg^{-1}=T_{gp}$ for $g\in G$, it is $G$-invariant.

\uli{By \eqref{eq:root-supports} in the proof of Lemma~\ref{lem:root-clopen-decomposition}, the inverse images of $\hat E_p^+$ under $\sigma_0\circ T_p$ and $\sigma_1$ differ only at $(p,p)$. Since $\hat E_p^+$ is clopen, the inverse images under the extended maps agree on $\partial D$. Both extended maps take values in $\{+,-\}$ there, so}
\begin{equation}\label{eq:boundary-labels}
 \widehat\sigma_0\circ\widehat T_p|_{\partial D}
   =\widehat\sigma_1|_{\partial D}.
\end{equation}

By \eqref{eq:boundary-labels}, the restriction $\widehat T_p|_{C_1}\colon C_1\to C_0$ is a homeomorphism. We have the filled diagram
\begin{equation}\label{eq:boundary-stack-maps}
\begin{tikzcd}[column sep=large,row sep=large]
 & \{+\} & \\
 C_1\arrow[ur,"\pi_1"]\arrow[rr,"\widehat T_p|_{C_1}"]
       \arrow[d,hook,"k_1"'] &&
 C_0\arrow[ul,"\pi_0"']\arrow[d,hook,"k_0"]\\
 \partial D\arrow[rr,"\widehat T_p|_{\partial D}"]
            \arrow[dr,"u_{\partial D}"'] &
 \phantom{.}\arrow[d,phantom,"{\overset{[\widehat T_p]}{\simeq}}" description] &
 \partial D\arrow[dl,"u_{\partial D}"]\\
 & {[\partial\cG]} &
\end{tikzcd}
\end{equation}
The bisection $[\widehat T_p]$ fills the lower triangle. 
Define the natural equivalence
\begin{equation}\label{eq:eta}
 \eta_+\colon B_1\xrightarrow{\sim}B_0 
  \colon\Sp\longrightarrow\Sh([\partial\cG];\Sp),
\end{equation}
by the composite
\begin{equation}\label{eq:eta-computation}
\begin{aligned}
 B_1
 &\overset{(1)}{\simeq} (u_{\partial D}\circ k_1)_!\circ\pi_1^*\\
 &\overset{(2)}{\simeq}
 (u_{\partial D}\circ k_0\circ(\widehat T_p|_{C_1}))_!\circ\pi_1^*\\
 &\overset{(3)}{\simeq} (u_{\partial D})_!\circ(k_0)_!\circ(\widehat T_p|_{C_1})_!
       \circ(\widehat T_p|_{C_1})^*\circ\pi_0^*\\
 &\overset{(4)}{\simeq} (u_{\partial D})_!\circ(k_0)_!\circ\pi_0^*\\
 &\overset{(5)}{\simeq} B_0 .
\end{aligned}
\end{equation}
Step (1) expands $B_1$ by \eqref{eq:boundary-functors} and composes the pushforwards. For step (2), precompose the equivalence in the lower triangle of \eqref{eq:boundary-stack-maps} with $k_1$. The middle square identifies $(\widehat T_p|_{\partial D})\circ k_1$ with $k_0\circ(\widehat T_p|_{C_1})$, giving the equivalence of maps from $C_1$ to $[\partial\cG]$. 
Step (3) separates the pushforwards and uses the upper triangle to identify $\pi_1^*$ with $(\widehat T_p|_{C_1})^*\circ\pi_0^*$. Step (4) uses the counit for the homeomorphism $\widehat T_p|_{C_1}$. Step (5) uses the definition of $B_0$ in \eqref{eq:boundary-functors}.
\uli{The equivalence $\eta_+$ is $G$-equivariant by invariance of the boundary bisection $[\widehat T_p]$.}
In view of \eqref{eq:localization-comparison} we can form \uli{the solid arrows in the diagram}
\begin{equation}\label{eq:localization-comparison1}
\begin{tikzcd}[column sep=normal]
 M_G(E)\arrow[r,"j_!"]\arrow[d,"{t_!-\,s_!}"'] &
 M_G(\hat{E}^+)\arrow[r,"i_+^*"]\arrow[dl,dotted,"r"]\arrow[d,"F_0-F_{1}"] &
 \one_G\arrow[r,"\delta_+"]\arrow[d,"B_{0}-B_{1}"] &
 \Sigma M_G(E)\arrow[d,"{\Sigma t_!-\Sigma s_!}"]\\
 M_G(V)\arrow[r,"j_{[\cG]!}\circ\lambda^*"'] & M_G([\cG])\arrow[r,"i_{[\partial\cG]}^*"'] &
 M_G([\partial\cG])\arrow[r,"\partial_{\cG}"'] & \Sigma M_G(V).
\end{tikzcd}
\end{equation}
\uli{The diagram \eqref{eq:localization-comparison1} and the equivalence \eqref{eq:eta} give}
\begin{equation}\label{gergerfewrfw}i^{*}_{[\partial \cG]}\circ (F_{0}-F_{1})\simeq (B_{0}-B_{1})\circ i^{*}_{+}\simeq 0
\end{equation}
\uli{By the fibre sequence \eqref{eq:controlled}, the map $F_0-F_1$ together with the nullhomotopy \eqref{gergerfewrfw} determines the dotted lift $r\colon M_G(\hat E^+)\to M_G(V)$ in \eqref{eq:localization-comparison1}.}

\uli{By \eqref{eq:localization-comparison1}, the map $t_!-s_!$ lifts $(F_0-F_1)\circ j_!$ with the nullhomotopy obtained by postcomposing $i_+^*\circ j_!\simeq 0$ with $B_0-B_1$. The interchange law for the homotopies $B_0-B_1\simeq 0$ and $i_+^*\circ j_!\simeq 0$ identifies this nullhomotopy with \eqref{gergerfewrfw} precomposed with $j_!$. The fibre property then gives $r\circ j_!\simeq t_!-s_!$, filling the left square of \eqref{eq:beta-zero}.}

\uli{Define the candidate dual Dirac map $\beta_0\colon\one_G\to P_T$ by taking cofibres of this square, using \eqref{eq:plus} and \eqref{eq:cell} to identify the two cofibres.}
\begin{equation}\label{eq:beta-zero}
\begin{tikzcd}[column sep=normal]
 M_G(E)\arrow[r,"j_!"]\arrow[d,equal] & M_G(\hat{E}^+)\arrow[r,"i_+^*"]\arrow[d,"r"] & \one_G\arrow[d,dotted,"\beta_{0}"]\\
 M_G(E)\arrow[r,"t_!-s_!"'] & M_G(V)\arrow[r,"c"'] & P_T.
\end{tikzcd}
\end{equation}

%
%
%
%

\section{The fixed-vertex calculation}\label{sec:fixed-vertex}

For a subgroup $H\leq G$, write $i_H^*\colon\Mot^G\to\Mot^H$ for restriction along the inclusion $i_H\colon BH\to BG$.

\begin{proposition}\label{prop:fixed-vertex-inverse}
If $H\leq G$ fixes a vertex of $T$, then the restriction $i_H^*(\beta_0)$ of \eqref{eq:beta-zero} is inverse to the restriction $i_H^*(\alpha)$ of the Dirac map \eqref{eq:dirac-lift}.
\end{proposition}
\begin{proof}
Choose a vertex $p\in V$ fixed by $H$. Recall from Section~\ref{sec:endpoint-functors} that $\hat{E}_p^\pm=E_p^\pm\sqcup\{\pm\}$ are the compact clopen pieces of $\hat{E}$ for the root $p$, where $ E^{+}_{p}$ is the  the set of edges for which $p$ lies on the target side.  Write $\pi_p\colon\hat{E}_p^+\to\{+\}$ for the projection and $\ell_p\colon\hat{E}_p^+\hookrightarrow\hat{E}^+$ for the clopen inclusion.   The inclusion of $\{+\}$ into $\hat{E}_p^+$ is a section of $\pi_p$ and composes with $\ell_p$ to give $i_+$, see also \eqref{eq:overview} for further $G$-equivariant maps used below.  Define the $H$-invariant clopen inverse image $A_i\coloneqq\widehat\sigma_i^{-1}(\hat{E}_p^+)$, with inclusion $\iota_i\colon A_i\hookrightarrow\widehat D$ and projection $q_i\colon A_i\to\{+\}$.
For later use we record the pullback squares
\begin{equation}\label{eq:root-clopen-pullback}
\begin{tikzcd}[column sep=large]
 A_i\arrow[r,"\widehat\sigma_i|_{A_i}"]\arrow[d,hook,"\iota_i"']  &
 \hat{E}_p^+\arrow[d,hook,"k\circ\ell_p"']   \\
 \widehat D\arrow[r,"\widehat\sigma_i"'] &
 \hat{E}\arrow[ul,phantom,"\lrcorner",very near start] &
\end{tikzcd}.
\end{equation}

\begin{lemma}\label{lem:root-clopen-decomposition} We have an equality \begin{equation}\label{eq:root-clopen-decomposition}
 A_0=\widehat T_p(A_1)\sqcup\{(p,p)\}.
\end{equation}
\end{lemma}
\begin{proof}
 For $(v,w)\in D$ with $(v,w)\ne(p,p)$, the table \eqref{eq:labels} gives
\[
 \sigma_0(T_p(v,w))\in\hat{E}_p^+
 \quad\Longleftrightarrow\quad
 \sigma_1(v,w)\in\hat{E}_p^+.
\]
In order to see this, for $v\ne p$ let $w_v$ be the neighbour of $v$ towards $p$. The permutation $T_p$ exchanges $(v,v)$ and $(v,w_v)$. At $(v,v)$, the right-hand condition fails because $\sigma_1(v,v)=-$, and the left-hand condition also fails: $\sigma_0(v,w_v)$ is either $-$ or an edge pointing away from $p$. At $(v,w_v)$, both conditions hold, since $\sigma_1(v,w_v)$ is either $+$ or an edge pointing towards $p$, while $\sigma_0(T_p(v,w_v))=+$. For every other adjacent pair $(v,w)$, including those with $v=p$, the permutation fixes $(v,w)$ and $p$ lies on the $v$-side of the edge. By \eqref{eq:labels}, both conditions then hold exactly when the edge is oriented from $w$ to $v$.
At $(p,p)$, only the left-hand condition holds. We conclude that\begin{equation}\label{eq:root-supports}
 T_p\bigl( A_{1}\cap D\bigr)
   =(A_{0}\cap D)\setminus\{(p,p)\}.
\end{equation}
Since clopens in $\widehat D$ are determined by their intersections with $D$, \eqref{eq:root-supports} gives the desired disjoint decomposition
\eqref{eq:root-clopen-decomposition}\uli{.}
  \end{proof}
 
Identifying $\Sp\simeq \Sh(\{+\},\Sp)$, define
\begin{equation}\label{eq:root-section}
 J_p\coloneqq(\ell_p)_!\circ\pi_p^*\colon\Sp\longrightarrow\Sh(\hat{E}^+;\Sp),
 \qquad i_+^*\circ J_p\simeq\mathrm{id}_{\Sp}.
\end{equation}
The functor is strongly continuous and $H$-equivariant. 
Write   $p\colon \{+\}\to V$ for the map selecting $p$.
\uli{Write $p_!$ for pushforward along $p$. We also use $J_p$ and $p_!$ for the maps on motives induced by these $H$-equivariant functors on sheaves.}

\begin{lemma}\label{lem:rJp}
We have an equivalence $i_H^*(r)\circ J_p\simeq p_!$.
\end{lemma}
\begin{proof}

We obtain the equivalence
\begin{equation}\label{eq:root-endpoint-composite}
\begin{aligned}
 F_i\circ J_p
 &\overset{(1)}{\simeq}
 u_!\circ\widehat\sigma_i^*\circ k_!\circ\ell_{p!}\circ\pi_p^*\\
 &\overset{(2)}{\simeq}
 u_!\circ\iota_{i!}\circ(\widehat\sigma_i|_{A_i})^*\circ\pi_p^*\\
 &\overset{(3)}{\simeq}u_!\circ\iota_{i!}\circ q_i^*.
\end{aligned}
\end{equation}

Step (1) expands $F_i$ and $J_p$ by \eqref{eq:endpoint-functors} and \eqref{eq:root-section}. Step (2) uses   base change along the pullback square \eqref{eq:root-clopen-pullback}. Step (3) uses $\pi_p\circ(\widehat\sigma_i|_{A_i})=q_i$.

Write $p_D\colon \{+\}\to D$ for the map selecting $(p,p)$\uli{. Set} $p_{\widehat D}\coloneqq  j_D\circ p_{D} $. These maps fit into the commutative diagram
\[
\begin{tikzcd}[column sep=large]
 \{+\}\arrow[r,"p_D"]\arrow[d,"p"']\arrow[rr,bend left=27,"p_{\widehat D}"] &
 D\arrow[r,hook,"j_D"]\arrow[d,"u_D"] & \widehat D\arrow[d,"u"]\\
 V & {[\cG|_D]}\arrow[l,"\lambda"]\arrow[r,hook,"j_{[\cG]}"'] & {[\cG]}.
\end{tikzcd}
\]
It gives the following equivalences of functors from $\Sp$ to $\Sh([\cG];\Sp)$.
\begin{equation}\label{eq:root-point-pushforward}
\begin{aligned}
 u_!\circ p_{\widehat D!}
 &\overset{(1)}{\simeq} j_{[\cG]!}\circ u_{D!}\circ p_{D!}\\
 &\overset{(2)}{\simeq} j_{[\cG]!}\circ\lambda^*\circ\lambda_!\circ u_{D!}\circ p_{D!}\\
 &\overset{(3)}{\simeq} j_{[\cG]!}\circ\lambda^*\circ p_!.
\end{aligned}
\end{equation}

Step (1) uses the equality $u\circ p_{\widehat D}=j_{[\cG]}\circ u_D\circ p_D$. Step (2) inserts $\lambda^*\circ\lambda_!\simeq\mathrm{id}$ because $\lambda$ is an equivalence. Step (3) uses the equality $\lambda\circ u_D\circ p_D=p$, since $\lambda$ is induced by the projection $D\to V$. 

 {Write $p_{A_0}\colon \{+\}\hookrightarrow A_0$ for the inclusion of $(p,p)$. By \eqref{eq:root-clopen-decomposition}, the maps $\widehat T_p|_{A_1}\colon A_1\hookrightarrow A_0$ and $p_{A_0}$ identify $A_1$ and $*$ with complementary clopen subsets of $A_0$.}
The maps in the next calculation fit into the diagram
\begin{equation}\label{eq:diamont} 
\begin{tikzcd}[column sep=large,row sep=large]
 & \{+\}\arrow[rr,equal] & & \{+\}  \arrow[dl,hook,"p_{A_0}"']\arrow[dd,hook,"p_{\widehat D}"]\\
 A_1\arrow[ur,"q_1"]\arrow[rr,hook,"\widehat T_p|_{A_1}"]\arrow[dr,"u\circ\iota_1"'] &
 \phantom{.}\arrow[d,phantom,"\simeq" description] &
 A_0\arrow[ul,"q_0"']\arrow[dl,"u\circ\iota_0"]\arrow[dr,hook,"\iota_0"] & \\
 & {[\cG]} & & \widehat D\arrow[ll,"u"'].
\end{tikzcd}
 \end{equation}
The germs of $\widehat T_p$ restricted to $A_1$ fill the triangle over $[\cG]$. We have the following equivalences of functors from $\Sp$ to $\Sh([\cG];\Sp)$.
\begin{equation}\label{eq:root-clopen-comparison}
\begin{aligned}
 (u_!\circ\iota_{1!}\circ q_1^*)\oplus(u_!\circ p_{\widehat D!})
 &\overset{(1)}{\simeq} u_!\circ\iota_{0!}\circ
 \bigl(((\widehat T_p|_{A_1})_!\circ q_1^*)\oplus p_{A_0!}\bigr)\\
 &\overset{(2)}{\simeq} u_!\circ\iota_{0!}\circ q_0^*.
\end{aligned}
\end{equation}
Step (1) uses the equivalence $u\circ\iota_1\simeq u\circ\iota_0\circ(\widehat T_p|_{A_1})\colon A_1\to[\cG]$ and the equality $p_{\widehat D}=\iota_0\circ p_{A_0}$ in \eqref{eq:diamont}, together with additivity of pushforward. For step (2), the restrictions of $q_0^*$ to the two clopen summands in \eqref{eq:root-clopen-decomposition} are $q_1^*$ and $\mathrm{id}_{\Sp}$, since $q_0\circ(\widehat T_p|_{A_1})=q_1$ and $q_0\circ p_{A_0}=\mathrm{id}_*$. Extension by zero from the two summands and direct sum therefore recover $q_0^*$.

Since $H$ fixes $p$, the flip $T_p$ and the point maps are $H$-equivariant. Substituting \eqref{eq:root-endpoint-composite} and \eqref{eq:root-point-pushforward} into \eqref{eq:root-clopen-comparison} gives the natural equivalence \uli{of} $H$-equivariant functors
\begin{equation}\label{eq:local-defect}
\hat \eta_{+}: (F_1\circ J_p)\oplus(j_{[\cG]!}\circ\lambda^*\circ p_!)
   \stackrel{\simeq}{\to} F_0\circ J_p
   \colon\Sp\longrightarrow\Sh([\cG];\Sp).
\end{equation}
Here the $F_i$ have the restricted $H$-actions. 
\uli{Pullback along $i_{[\partial\cG]}$ sends the point summand to zero and identifies $i_{[\partial\cG]}^*\circ F_i\circ J_p$ with $B_i$ by \eqref{eq:boundary-comparison} and \eqref{eq:root-section}. Under these identifications, both equivalences are induced by the germs of $\widehat T_p$ on $C_1$, so we have the following comparison of natural equivalences of $H$-equivariant functors on sheaves}
\begin{equation}\label{eq:etas}
 \uli{\eta_+\simeq i_{[\partial\cG]}^*(\hat\eta_+).}
\end{equation}

 We have the following chain of equivalences of maps $\one_H\to i_H^*M_G([\cG])$ in $\Mot^H$.
\begin{equation}\label{eq:relative-defect}
\begin{aligned}
 i_H^*(F_0-F_1)\circ J_p
 &\overset{(1)}{\simeq} i_H^*(F_0)\circ J_p-i_H^*(F_1)\circ J_p\\
 &\overset{(2)}{\simeq} i_H^*(F_1)\circ J_p
   +i_H^*(j_{[\cG]!}\circ\lambda^*)\circ p_!
   -i_H^*(F_1)\circ J_p\\
 &\overset{(3)}{\simeq} i_H^*(j_{[\cG]!}\circ\lambda^*)\circ p_!.
\end{aligned}
\end{equation}
Step (1) uses additivity of composition.  Step (2) applies $\U^H$ to \eqref{eq:local-defect}, so the direct sum of the two functors induces the sum of their maps on motives. Step (3) cancels the two copies of $i_H^*(F_1)\circ J_p$ in the mapping anima.

Postcomposing \eqref{eq:relative-defect} with $i_H^*(i_{[\partial\cG]}^*)$ gives the upper arrow in the following square in $\Map_{\Mot^H}(\one_H,i_H^*M_G([\partial\cG]))$.
\begin{equation}\label{eq:relative-defect-boundary}
\begin{tikzcd}[column sep=normal]
 i_H^*\bigl(i_{[\partial\cG]}^*\circ(F_0-F_1)\bigr)\circ J_p
   \arrow[r,"\simeq"]\arrow[d,"\simeq"']
   \arrow[dr,phantom,"\simeq" description] &
 i_H^*(i_{[\partial\cG]}^*\circ j_{[\cG]!}\circ\lambda^*)\circ p_!
   \arrow[d,"\simeq"]\\
 i_H^*(B_0-B_1)\arrow[r,"\simeq"'] & 0 .
\end{tikzcd}
\end{equation}
 The left equivalence uses \eqref{eq:boundary-comparison} and $i_+^*\circ J_p\simeq\mathrm{id}$ from \eqref{eq:root-section}.

The boundary of \eqref{eq:relative-defect-boundary} is a loop in this mapping anima. To contract it, we apply $i_{[\partial\cG]}^*$ to \eqref{eq:local-defect}. The fibre sequence \eqref{eq:controlled} gives the nullhomotopy of the point summand on the right of \eqref{eq:relative-defect-boundary}. The composition along the upper right corner is precisely induced by the right-hand side of \eqref{eq:etas}, while the composition along the lower left corner is given \uli{by} the left-hand side. 
Hence  \eqref{eq:etas} gives the filler.

%

\uli{Applying the exact restriction $i_H^*$ and then $\Map_{\Mot^H}(\one_H,-)$ to the lower fibre sequence in \eqref{eq:localization-comparison} gives the following pullback square of mapping anima.}
\begin{equation}\label{eq:fixed-lifts-pullback}
\begin{tikzcd}[column sep=huge]
 \Map(\one_H,i_H^*M_G(V))
   \arrow[r,"{i_H^*(j_{[\cG]!}\circ\lambda^*)\circ-}"]\arrow[d] &
 \Map(\one_H,i_H^*M_G([\cG]))
   \arrow[d,"{i_H^*(i_{[\partial\cG]}^*)\circ-}"]\\
 *\arrow[r,"0"'] &
 \Map(\one_H,i_H^*M_G([\partial\cG]))
   \arrow[ul,phantom,"\lrcorner",very near start].
\end{tikzcd}
\end{equation} In view of the definition $r$ in \eqref{eq:localization-comparison1}
the point $i_H^*(r)\circ J_p$ in $\Map(\one_H,i_H^*M_G(V))$ has upper-right entry $i_H^*(F_0-F_1)\circ J_p$, with its zero homotopy 
$ i_H^*(i_{[\partial\cG]}^*) \circ i_H^*(F_0-F_1)\circ J_p \simeq 0$   given by $i_{H}^{*}\eqref{gergerfewrfw}\circ J_{p}$.
 The point $p_!$ has upper-right entry $i_H^*(j_{[\cG]!}\circ\lambda^*)\circ p_!$, with its   zero  homotopy 
  given by the fibre sequence \eqref{eq:controlled}.  

Equation \eqref{eq:relative-defect} identifies the upper-right entries. The filler in \eqref{eq:relative-defect-boundary} gives the compatibility with their boundary equivalences to zero. The pullback \eqref{eq:fixed-lifts-pullback} thus gives $i_H^*(r)\circ J_p\simeq p_!$.
\end{proof} We obtain
\begin{equation}\label{eq:fixed-root}
\begin{aligned}
 i_H^*(\beta_0)
 &\overset{(1)}{\simeq} i_H^*(\beta_0)\circ i_H^*(i_+^*)\circ J_p\\
 &\overset{(2)}{\simeq} i_H^*(c)\circ i_H^*(r)\circ J_p\\
 &\overset{(3)}{\simeq} i_H^*(c)\circ p_!,\\[0.4em]
 i_H^*(\alpha\circ\beta_0)
 &\overset{(4)}{\simeq} i_H^*(\alpha)\circ i_H^*(\beta_0)\\
 &\overset{(5)}{\simeq} i_H^*(\alpha)\circ i_H^*(c)\circ p_!\\
 &\overset{(6)}{\simeq} i_H^*(\pi_{V!})\circ p_!\\
 &\overset{(7)}{\simeq} \mathrm{id}_{\one_H}.
\end{aligned}
\end{equation}
Step (1) inserts the identity $i_H^*(i_+^*)\circ J_p\simeq\mathrm{id}_{\one_H}$ from \eqref{eq:root-section}. Step (2) uses the right square in \eqref{eq:beta-zero}. 
Step (3) uses $i_H^*(r)\circ J_p\simeq p_!$ from Lemma \ref{lem:rJp}. Step (4) uses functoriality of restriction and step (5) uses the first calculation. Step (6) uses $\alpha\circ c\simeq\pi_{V!}$ from \eqref{eq:dirac-lift}. Step (7) uses  $\pi_V\circ p=\mathrm{id}_*$.

By Lemma~\ref{lem:tree-model}, $\mu$ is a monomorphism, so $\mu_!$ is fully faithful \cite[Proposition~4.4]{Duenzinger}. The triangle identity and Lemma~\ref{lem:dirac-assembly} imply that $\mu^*(\alpha)$ is an equivalence. The $H$-fixed vertex $p$ defines a map $BH\to V_{/G}$ over $BG$. Let $q_p\colon BH\to Y$ be its composite with $V_{/G}\to Y$ in \eqref{eq:tree-pushout}. Then $i_H\simeq\mu\circ q_p$, so
\[
 i_H^*(\alpha)\simeq q_p^*\mu^*(\alpha).
\]
This is an equivalence because $\mu^*(\alpha)$ is an equivalence. Equation \eqref{eq:fixed-root} gives $i_H^*(\alpha)\circ i_H^*(\beta_0)\simeq\mathrm{id}_{\one_H}$, hence $i_H^*(\beta_0)$ is the inverse of $i_H^*(\alpha)$.
\end{proof}

\begin{proof}[Proof of Theorem~\ref{thm:tree}]
By Proposition~\ref{prop:fixed-vertex-inverse}, $i_H^*(\beta_0\circ\alpha)$ is an equivalence for every $H\in\cF_T$. The restrictions to the orbit objects $BH$ detect equivalences in $\Mot(E_{\cF_T}G)$ by \eqref{eq:family-motives-limit}, so $\mu^*(\beta_0\circ\alpha)$ is an equivalence. Since $P_T$ lies in the image of $\mu_!$ by \eqref{eq:assembly} and $\mu^*\mu_!\simeq\mathrm{id}$, the map $\beta_0\circ\alpha$ is an equivalence. Define the dual Dirac map for the family $\cF_T$ by
\begin{equation}\label{eq:beta}
 \beta\coloneqq(\beta_0\circ\alpha)^{-1}\circ\beta_0
   \colon\one_G\longrightarrow P_T,
 \qquad \beta\circ\alpha\simeq\mathrm{id}_{P_T}.
\end{equation}
The corresponding motivic $\gamma$-element \eqref{eq:gamma-family} is
\begin{equation}\label{eq:tree-gamma}
 \gamma_{\cF_T}=\alpha\circ\beta\colon\one_G\longrightarrow\one_G.
\end{equation}
\end{proof}

\section{Examples and comparison with previous results}\label{sec:consequences}


\begin{example}[The infinite cyclic group]\label{ex:infinite-cyclic}
D\"unzinger proved that $\mathbb Z\in\SI$ \cite[Theorem~6.1]{Duenzinger}. \uli{The translation action of $\mathbb Z$ on the simplicial line has trivial vertex stabilizers, so Corollary~\ref{cor:closure} gives $\mathbb Z\in\SI$.}
\hB
\end{example}

\begin{example}[Baumslag--Solitar groups]\label{ex:baumslag-solitar}
For integers $m,n\geq 1$, the tree criterion gives an alternative proof that $\operatorname{BS}(m,n)\in\SI$. This inclusion also follows from D\"unzinger's result that groups satisfying Farrell--Jones belong to $\SI$ \cite[Corollary~9.9]{Duenzinger}, together with the Farrell--Jones theorem for localising invariants for graphs of abelian groups \cite[Theorem~1.14(8)]{BunkeKasprowskiWinges}.

Define the Baumslag--Solitar group by
\begin{equation}\label{eq:baumslag-solitar}
 \operatorname{BS}(m,n)\coloneqq\langle a,t\mid t a^m t^{-1}=a^n\rangle\uli{.}
\end{equation}
This is the HNN extension of $\langle a\rangle\cong\mathbb Z$ along the maps $\mathbb Z\to\mathbb Z$ given by multiplication by $m$ and $n$. By \eqref{eq:amalgam-hnn} and Example~\ref{ex:infinite-cyclic}, these groups lie in $\SI$. On their Bass--Serre trees the vertex stabilizers are the conjugates of $\langle a\rangle$ by \eqref{eq:vertex-stabilizer}. \hB
\end{example}

Examples~\ref{ex:bridson-grunewald} and~\ref{ex:higman} apply \eqref{eq:amalgam-hnn} to amalgams over free groups of rank two. Both groups are torsion-free and have no nontrivial finite quotients \cite[\S\S 4.1--4.2]{BridsonGrunewald}. They lie outside the class of fundamental groups of graphs of abelian or virtually cyclic groups in the Farrell--Jones theorem used in Example~\ref{ex:baumslag-solitar} \cite[Theorem~1.14(8)]{BunkeKasprowskiWinges}. Indeed, a cycle in the underlying graph gives an infinite cyclic quotient. For a tree of abelian groups, the abelianization is the colimit of the vertex groups along the edge embeddings, and each vertex group injects into this colimit. A nontrivial finitely generated fundamental group of such a tree of groups therefore has nonzero abelianization and hence a nontrivial finite quotient. In the torsion-free case, virtually cyclic vertex groups would be cyclic.

\begin{example}[The Bridson--Grunewald groups]\label{ex:bridson-grunewald}
For $p\geq2$, Bridson and Grunewald construct a group $B_p$ with no nontrivial finite quotients by amalgamating two copies of $\operatorname{BS}(p,p+1)$ along a free subgroup of rank two\uli{, with the gluing exchanging the two free generators} \cite[\S 4.2]{BridsonGrunewald}. Example~\ref{ex:baumslag-solitar} places both vertex groups in $\SI$, so the amalgamated free product case of \eqref{eq:amalgam-hnn} gives $B_p\in\SI$. In particular, $B_2$ is obtained from two copies of $\operatorname{BS}(2,3)$. \hB
\end{example}

\begin{example}[Higman's group]\label{ex:higman}
Higman's group is an amalgam of two groups over a free subgroup of rank two. Each of these two vertex groups is itself an amalgam of two copies of $\operatorname{BS}(1,2)$ over an infinite cyclic subgroup \cite[\S 4.1]{BridsonGrunewald}. Since $\operatorname{BS}(1,2)$ belongs to $\SI$ by Example~\ref{ex:baumslag-solitar}, the amalgamated free product case of \eqref{eq:amalgam-hnn} gives membership in $\SI$ for the two vertex groups and for Higman's group. \hB
\end{example}

\begin{example}[Linnell's class and three-manifold groups]\label{ex:three-manifold-groups}
Linnell's class $\mathcal C$ is generated by free groups under directed unions and extensions with elementary amenable quotients \cite[\S 1]{KielakLinton}. Every finite group belongs to $\SI$, and $\mathbb Z\in\SI$ by \cite[Theorem~6.1]{Duenzinger}. Since every abelian group is a filtered union of finitely generated abelian groups, \uli{closure of $\SI$ under extensions and filtered colimits with injective transition maps} \cite[Theorem~9.6]{Duenzinger} \uli{implies} that all elementary amenable groups belong to $\SI$. Its free-product closure gives the same conclusion for all free groups. Consequently $\mathcal C\subseteq\SI$. Theorem~\ref{thm:graphs} therefore puts the fundamental group of any connected graph of groups with vertex groups in $\mathcal C$ in $\SI$. Kielak and Linton prove that every three-manifold group belongs to $\mathcal C$ \cite[Theorem~1.4]{KielakLinton}. In particular, the conclusion applies to graphs of groups with three-manifold vertex groups and any injective edge homomorphisms. \hB
\end{example}

\section*{Acknowledgements}
This work was supported by the Deutsche Forschungsgemeinschaft (DFG, German Research Foundation) through the Collaborative Research Centre \href{https://sfb1785.app.uni-regensburg.de/}{CRC~1785, \emph{Generalised Motivic Methods in Geometry}}.

\section*{AI statement}
This paper was written in conversation with ChatGPT.


\begin{thebibliography}{99}
\bibitem{BridsonGrunewald} M. R. Bridson and F. J. Grunewald, \emph{Grothendieck's problems concerning profinite completions and representations of groups}, Annals of Mathematics \textbf{160} (2004), 359--373. \href{https://annals.math.princeton.edu/wp-content/uploads/annals-v160-n1-p08.pdf}{Article}.
\bibitem{BunkeKasprowskiWinges} U. Bunke, D. Kasprowski and C. Winges, \emph{On the Farrell--Jones conjecture for localising invariants}, Advances in Mathematics \textbf{489} (2026), 110788. \href{https://doi.org/10.1016/j.aim.2026.110788}{doi:10.1016/j.aim.2026.110788}.
\bibitem{CortinasThom}
G.~Corti\~nas and A.~Thom, \emph{Bivariant algebraic $K$-theory}, Journal f\"ur die reine und angewandte Mathematik \textbf{610} (2007), 71--123. \href{https://doi.org/10.1515/CRELLE.2007.068}{doi:10.1515/CRELLE.2007.068}.
\bibitem{Duenzinger}
B.~D\"unzinger, \emph{Categorical Assembly}, doctoral dissertation, Universit\"at Regensburg, 2026.
\bibitem{Efimov} A. I. Efimov, \emph{$K$-theory and localizing invariants of large categories}, \uli{preprint, 2024, revised 2026. \href{https://arxiv.org/abs/2405.12169v4}{arXiv:2405.12169v4}.}
\bibitem{Ellis}
E.~Ellis, \emph{Equivariant algebraic $kk$-theory and adjointness theorems}, Journal of Algebra \textbf{398} (2014), 200--226. \href{https://doi.org/10.1016/j.jalgebra.2013.09.023}{doi:10.1016/j.jalgebra.2013.09.023}.
\bibitem{GlaeserSantamaria}
M.~J.~Glaeser Santamar\'ia, \emph{Haces superiores sobre grupoides \'etale}, undergraduate thesis, Universidad de Buenos Aires, 2025.
\href{https://bibliotecadigital.exactas.uba.ar/collection/seminario/document/seminario_nMAT000999_GlaeserSantamaria}{Repository record}.
\bibitem{JulgValette}
P.~Julg and A.~Valette, \emph{$K$-theoretic amenability for $\mathrm{SL}_2(\mathbb Q_p)$, and the action on the associated tree}, Journal of Functional Analysis \textbf{58} (1984), 194--215. \href{https://doi.org/10.1016/0022-1236(84)90039-9}{doi:10.1016/0022-1236(84)90039-9}.
\bibitem{Kasparov}
G.~G.~Kasparov, \emph{Equivariant $KK$-theory and the Novikov conjecture}, Inventiones Mathematicae \textbf{91} (1988), 147--201. \href{https://doi.org/10.1007/BF01404917}{doi:10.1007/BF01404917}.
\bibitem{KielakLinton} D.~Kielak and M.~Linton, \emph{Group rings of three-manifold groups}, Proceedings of the American Mathematical Society \textbf{152} (2024), 1939--1946. \href{https://doi.org/10.1090/proc/16716}{doi:10.1090/proc/16716}.
\bibitem{MatsnevResende} D. Matsnev and P. Resende, \emph{\'Etale groupoids as germ groupoids and their base extensions}, Proc. Edinb. Math. Soc. \textbf{53} (2010), 765--785. \href{https://doi.org/10.1017/S001309150800076X}{doi:10.1017/S001309150800076X}.
\bibitem{Nico} V. Nico, \emph{Algebraic bivariant $K$-theory for groups acting on trees}, preprint, 11 December 2026. \href{https://arxiv.org/abs/2612.18972v1}{arXiv:2612.18972v1}.
\bibitem{Paterson} A.~L.~T.~Paterson, \emph{Groupoids, Inverse Semigroups, and Their Operator Algebras}, Progress in Mathematics \textbf{170}, Birkh\"auser, Boston, 1999. \href{https://doi.org/10.1007/978-1-4612-1774-9}{doi:10.1007/978-1-4612-1774-9}.
\bibitem{Pimsner} M. V. Pimsner, \emph{$KK$-groups of crossed products by groups acting on trees}, Inventiones Mathematicae \textbf{86} (1986), 603--634. \uli{\href{https://doi.org/10.1007/BF01389271}{doi:10.1007/BF01389271}.}
\bibitem{Serre} J.-P. Serre, \emph{Trees}, translated from the French by J. Stillwell, Springer-Verlag, Berlin--Heidelberg, 1980. \href{https://doi.org/10.1007/978-3-642-61856-7}{doi:10.1007/978-3-642-61856-7}.
\bibitem{Steinberg} B. Steinberg, \emph{A groupoid approach to discrete inverse semigroup algebras}, Advances in Mathematics \textbf{223} (2010), 689--727. \href{https://arxiv.org/abs/0903.3456}{arXiv:0903.3456}.
\bibitem{Volpe}
M.~Volpe, \emph{The six operations in topology}, J.~Topol. \textbf{18} (2025), e70050. \uli{\href{https://doi.org/10.1112/topo.70050}{doi:10.1112/topo.70050}.}
\end{thebibliography}
\end{document}